\documentclass[11pt]{article}
\usepackage[T1]{fontenc}
\usepackage[utf8]{inputenc}
\usepackage{lmodern}
\usepackage[margin=1in]{geometry}
\usepackage{amsmath,amssymb,amsthm,mathtools,aliascnt}
\usepackage{microtype,booktabs,array,enumitem}
\usepackage[numbers,sort&compress]{natbib}
\usepackage[colorlinks=true,linkcolor=blue,citecolor=blue,urlcolor=blue]{hyperref}
\usepackage[nameinlink,noabbrev]{cleveref}
\newtheorem{theorem}{Theorem}[section]
\newaliascnt{lemma}{theorem}
\newtheorem{lemma}[lemma]{Lemma}
\aliascntresetthe{lemma}
\newaliascnt{proposition}{theorem}
\newtheorem{proposition}[proposition]{Proposition}
\aliascntresetthe{proposition}
\newaliascnt{corollary}{theorem}
\newtheorem{corollary}[corollary]{Corollary}
\aliascntresetthe{corollary}
\theoremstyle{definition}
\newaliascnt{definition}{theorem}

\aliascntresetthe{definition}
\theoremstyle{remark}
\newaliascnt{remark}{theorem}
\newtheorem{remark}[remark]{Remark}
\aliascntresetthe{remark}
\DeclareMathOperator{\dist}{dist}

\DeclareMathOperator{\conv}{conv}
\DeclareMathOperator{\prox}{prox}
\DeclareMathOperator{\Lip}{Lip}
\DeclareMathOperator{\ggr}{ggr}
\DeclareMathOperator{\diag}{diag}
\DeclareMathOperator{\range}{range}
\newcommand{\R}{\mathbb R}
\newcommand{\Sp}{\mathbb S_{++}}
\newcommand{\B}{\mathbb B}

\newcommand{\norm}[1]{\lVert #1\rVert}
\newcommand{\upd}{\mathcal U}
\newcommand{\eps}{\varepsilon}
\newcommand{\parC}{\partial_C}
\newcommand{\parL}{\partial_L}
\newcommand{\calV}{\mathcal V}
\title{Arbitrarily Slow Linear Convergence of Nonsmooth BFGS\\
Despite Identical Local Variational Data}
\author{Yongjun Chen\\[3pt]
  \small Department of Mathematical Sciences, Tsinghua University,\\
  \small Beijing 100084, China\\
  \small E-mail: \href{mailto:yongjun-24@mails.tsinghua.edu.cn}{\texttt{yongjun-24@mails.tsinghua.edu.cn}}}
\hypersetup{pdfauthor={Yongjun Chen}}
\date{}
\begin{document}
\maketitle
\begin{abstract}
We construct coercive, globally Lipschitz, semialgebraic functions on
$\R^4$ with identical local variational data and sharp BFGS convergence
factors tending to one. For each objective, BFGS starts with the identity
metric and uses the same unit-first Armijo--strong-Wolfe search. From
a nonempty open set of initial points, the iterates converge to the unique
nonsmooth global minimizer. The objective values, including rejected trials,
converge R-linearly. Their sharp factor is the sixth root of the radial
multiplier of an attracting six-step orbit in normalized coordinates.
Across the family, the localized inverse subdifferential and the exact
metric-regularity, tilt-stability, quadratic-growth, square-root
Kurdyka--\L{}ojasiewicz, and Goldstein-growth moduli coincide. For each
fixed proximal parameter, the global proximal mappings and Moreau
envelopes agree near the origin. At one common parameter, each
envelope Hessian has condition number two. Even taken together, these
data give no uniform upper bound strictly less than one on the BFGS factor.
\end{abstract}


\section{Introduction}

The Broyden--Fletcher--Goldfarb--Shanno (BFGS) method, introduced by Broyden, Fletcher, Goldfarb, and Shanno \cite{Broyden1970,Fletcher1970,Goldfarb1970,Shanno1970}, estimates curvature
from the change in gradient along each accepted step
\cite{DennisMore1977,Nocedal1992,NocedalWright2006}. On a smooth
objective, this gradient difference records the action of the Hessian
along the step. At a nonsmooth minimizer, gradients at nearby points
can differ by a fixed amount even as the distance between the points
tends to zero. Yet Lewis and Overton \cite{LewisOverton2013} observed
that BFGS often reduces the objective error at a linear rate, even when rejected line-search trials count toward the
cost. Nonsmooth controller design provides a practical example of the
use of quasi-Newton updates. The HIFOO package combines them with
bundling and gradient sampling to optimize fixed-order controllers
\cite{BurkeHenrionLewisOverton2006}.

What property of the objective explains the observed rate? Lewis
\cite[Section~5, p.~880]{Lewis2014} posed this question for nonsmooth
BFGS on semialgebraic functions. We study a quantitative version of this question.
Suppose full BFGS converges to a nonsmooth minimizer and its trial
values converge R-linearly to the minimum. Fix the initial inverse
metric and the line-search policy. If several objectives share the same
local subdifferential and proximal data specified below, must their sharp
asymptotic factors admit a common upper bound $q<1$? We construct a
family for which the factors approach one.

\subsection{What is known about the BFGS rate?}

Smooth theory identifies two ways in which curvature enters a rate
estimate. Locally, the Dennis--Mor\'e characterization relates
superlinear convergence to how accurately the approximate Hessians act
on the steps actually taken \cite{DennisMore1974}. Under suitable
smoothness and strong convexity assumptions, Rodomanov and Nesterov
\cite{RodomanovNesterov2022} give explicit local superlinear bounds for
classical quasi-Newton updates, including BFGS. Globally, for BFGS with an
Armijo--Wolfe search, Jin, Jiang, and Mokhtari
\cite{JinJiangMokhtari2024} derive a linear estimate in terms of
the strong convexity modulus and the Lipschitz constant of the gradient.
At a nonsmooth minimizer there need be no limiting Hessian against
which to measure a secant, even when the minimizer has quadratic growth.

Nonsmooth examples already show why the line search matters. For the
absolute-value function, Lewis and Overton \cite{LewisOverton2013}
analyzed the trial values for a weak-Wolfe search with $c_1=0$.
The same example illustrates their reason for choosing weak Wolfe.
On a line through the kink of $|t|$, crossing zero reverses the sign of
the directional derivative but preserves its magnitude, so no
differentiable trial satisfies the strong-Wolfe curvature test. In our examples the strong-Wolfe test is satisfied
along the constructed runs, and eventually the first unit trial succeeds
at every iteration. Thus the slow convergence persists even when each step
costs a single trial.

The behavior of full BFGS is also understood on several convex models. Lewis and Zhang
\cite{LewisZhang2015} analyzed a two-dimensional convex example with exact
line searches and showed that, for the maximum of two affine functions,
their inexact-search method cannot converge to a nonstationary point.
Xie and W\"achter \cite{XieWachter2017} showed that BFGS detects an
unbounded direction on a class of unbounded-below piecewise linear
functions. Guo and Lewis \cite{GuoLewis2018} extended Powell's classical
convergence argument \cite{Powell1971} to a class of convex functions with isolated
nonsmooth minimizers, including the Euclidean norm.
Gebken \cite{Gebken2026} established criticality and local exploration
results for piecewise differentiable objectives under assumptions on the
iterates and the spectra of the quasi-Newton matrices. For a sequence that converges to a minimizer, the remaining question
is how fast its objective values approach the minimum.

For smooth nonconvex
objectives, Dai \cite{Dai2002} exhibited a six-point cycle showing
that BFGS with Wolfe line searches can fail to converge; Li and Fukushima \cite{LiFukushima2001} restored global convergence by modifying the update to preserve positive curvature. In our
construction the six phases recur in normalized coordinates while the
iterates themselves converge to the unique global minimizer. The
choice of update also matters. Curtis, Robinson, and Zhou
\cite{CurtisRobinsonZhou2020} obtained global convergence guarantees
for a self-correcting variable-metric framework, and Asl and Overton
\cite{AslOverton2021} exhibited failures of scaled memoryless BFGS on
nonsmooth convex examples. Here every accepted secant enters the
standard full BFGS update.

\subsection{Which local data might control the rate?}

One group of candidates describes the response of a minimizer to a
small linear tilt. Tilt stability measures how far the local minimizer
moves under that perturbation \cite{PoliquinRockafellar1998}. The
localized inverse subdifferential records nearby solutions of the
corresponding stationarity inclusion. Strong metric regularity gives a
single-valued Lipschitz localization of this inverse
\cite{DontchevRockafellar2014}. Under suitable regularity assumptions,
tilt stability, strong metric regularity, and uniform quadratic growth
are equivalent \cite{DrusvyatskiyLewis2013}. These quantities can have
algorithmic consequences. For convex composite minimization,
Drusvyatskiy and Lewis \cite{DrusvyatskiyLewis2018} related quadratic
growth to a proximal-gradient error bound that yields linear convergence.

A second group measures the size of nearby subgradients. Semialgebraic
functions satisfy a nonsmooth Kurdyka--\L{}ojasiewicz (KL) inequality
\cite{BolteDaniilidisLewisShiota2007}. Its square-root form bounds the
subgradient norm from below by a multiple of the square root of the objective
gap. Combined with sufficient decrease and a relative error estimate,
this gives a route to linear convergence \cite{AttouchBolteSvaiter2013}.
The Goldstein modulus instead measures how large a neighborhood is needed
before convex combinations of nearby gradients can be small
\cite{KongLewis2024}. Using such neighborhood information, Davis and
Jiang \cite{DavisJiang2025} designed a first-order method with a local
nearly linear rate under quadratic growth and additional structural
assumptions. BFGS draws its curvature information from the gradients
at the endpoints of its accepted steps. This leaves open how much the
above moduli reveal about those particular gradient differences.

\subsection{Our result}

Our main contribution is a negative answer to the question above: the specified local data impose no uniform rate bound. We establish it by constructing coercive, globally Lipschitz, semialgebraic objectives
$F_m:\R^4\to\R$, each with a unique nonsmooth global minimizer at the
origin. Starting with $H_0=I_4$ and using the same unit-first
Armijo--strong-Wolfe search, full BFGS converges from a nonempty open
set of initial points for each $m$. All gradient queries occur at
differentiability points. The sharp factor for the objective values,
counting every line-search trial, satisfies
\[
 0<\mathcal R_m=\rho_m^{1/6}<1,\qquad \mathcal R_m\longrightarrow1.
\]
Across this family, the localized inverse subdifferential and the exact
metric-regularity, tilt-stability, quadratic-growth, square-root KL,
and Goldstein-growth moduli coincide. We also compare the proximal
mapping and the Moreau envelope, which record the minimizers and values
of quadratically regularized problems
\cite[Definition~1.22]{RockafellarWets1998}. For each fixed proximal
parameter both agree near the origin across the family. At one common
parameter the envelope Hessian has condition number two.

The construction explains how these facts coexist. Near the origin each
objective has the form $f_m(w)+az^2$, where $f_m$ is positively
homogeneous and grows at least linearly in $\|w\|$. Small subgradient
residuals force $w=0$, so the inverse subdifferential near zero is determined by the
same scalar quadratic for every $m$. The BFGS iterates approach along
directions with $w\ne0$. Over six steps the angular dynamics return
toward an attracting orbit, and the asymptotic radial multiplier
$\rho_m$ can be made arbitrarily close to one: the six-step angular return is a rotation through angle $2\pi/m$, which approaches the identity as $m\to\infty$, so the per-cycle radial contraction approaches one. Thus the local data
listed above, even taken together, give no uniform factor bound below one.

Section~\ref{sec:prelim} fixes the search, the query count, and the
conventions for the local moduli. Section~\ref{sec:main} states the
theorem. Sections~\ref{sec:cell} and~\ref{sec:lift} construct the
six-phase dynamics and the entrance from the identity metric.
Section~\ref{sec:geometry} computes the common local data, and
Section~\ref{sec:discussion} gives consequences and open questions.
The appendices contain the finite certificate and the entrance details.

\section{Algorithm, rates, and local conditioning}\label{sec:prelim}

This section fixes the notation and the three ingredients used throughout: the BFGS update and line search, the query clock that defines the sharp factor, and the exact local moduli compared across the family. All norms are Euclidean, or the associated operator norms unless otherwise
specified. We write $\Sp^n$ for the positive definite symmetric matrices,
$B_r(x)$ for an open ball, and $\B$ for the closed unit ball. A function is
semialgebraic when its graph is a finite union of sets defined by polynomial
equalities and inequalities. Coercivity means $F(x)\to+\infty$ as
$\norm{x}\to\infty$.

For a locally Lipschitz function $F:\R^n\to\R$, the Fr\'echet
(regular) subdifferential is
\[
 \widehat\partial F(X)=\left\{v\in\R^n:
 \liminf_{\substack{Y\to X\\Y\ne X}}
 \frac{F(Y)-F(X)-v^T(Y-X)}{\norm{Y-X}}\ge0\right\}.
\]
The limiting subdifferential is
\[
 \parL F(X)=\left\{v:\ \exists\,X_\nu\to X,\
 F(X_\nu)\to F(X),\
 v_\nu\to v,\
 v_\nu\in\widehat\partial F(X_\nu)\right\};
\]
see \citet[Definition~8.3]{RockafellarWets1998}. Let
$\mathcal D_F$ be the set of differentiability points of $F$. The
Clarke subdifferential is
\[
 \parC F(X)=\overline{\conv}\left\{v:\
 \exists\,X_\nu\in\mathcal D_F,\
 X_\nu\to X,\
 \nabla F(X_\nu)\to v\right\},
\]
where $\overline{\conv}$ denotes the closed convex hull; see
\citet{Clarke1990}. All algorithmic gradient queries below occur in
$\mathcal D_F$.

\subsection{The fixed BFGS implementation}
Given $X_k$ and $H_k\in\Sp^n$, set
\begin{equation}\label{eq:bfgs}
 p_k=-H_k\nabla F(X_k),\quad X_{k+1}=X_k+\alpha_kp_k,
 \quad H_{k+1}=\upd(H_k,s_k,y_k),
\end{equation}
where $s_k=\alpha_kp_k$, $y_k=\nabla F(X_{k+1})-\nabla F(X_k)$, and
\begin{equation}\label{eq:inverse}
 \upd(H,s,y)=
 \left(I-\frac{sy^T}{s^Ty}\right)H
 \left(I-\frac{ys^T}{s^Ty}\right)+\frac{ss^T}{s^Ty}.
\end{equation}
For the negative result, fix $c_1=1/200$ and $c_2=9/10$. A trial
$\alpha>0$ is accepted when
\begin{align}
 F(X_k+\alpha p_k)&\le F(X_k)+c_1\alpha\nabla F(X_k)^Tp_k,
                                                    \label{eq:armijo}\\
 |\nabla F(X_k+\alpha p_k)^Tp_k|&\le-c_2\nabla F(X_k)^Tp_k.
                                                    \label{eq:strongwolfe}
\end{align}
The conditions \eqref{eq:armijo}--\eqref{eq:strongwolfe} are the
standard sufficient-decrease and strong-Wolfe tests
\cite[Chapter~3]{NocedalWright2006}. To fix the implementation, define
\[
 \phi_k(\alpha)=F(X_k+\alpha p_k),\qquad
 A_k(\alpha)=\phi_k(\alpha)-\phi_k(0)-c_1\alpha\phi_k'(0).
\]
At a nonstationary iterate, $\phi_k'(0)=-\nabla F(X_k)^TH_k\nabla F(X_k)<0$.
For the inner search index $j$, initialize
$(\ell_0,u_0,\alpha_0)=(0,+\infty,1)$ and accept the first trial for which
\[
 A_k(\alpha_j)\le0,\qquad
 |\phi_k'(\alpha_j)|\le-c_2\phi_k'(0).
\]
At every rejected trial, update the bracket by
\begin{equation}\label{eq:searchbracket}
 (\ell_{j+1},u_{j+1})=
 \begin{cases}
 (\ell_j,\alpha_j),&A_k(\alpha_j)>0,\\
 (\alpha_j,u_j),&A_k(\alpha_j)\le0,\
                    \phi_k'(\alpha_j)<c_2\phi_k'(0),\\
 (\ell_j,\alpha_j),&A_k(\alpha_j)\le0,\
                    \phi_k'(\alpha_j)>-c_2\phi_k'(0),
 \end{cases}
\end{equation}
and set
\begin{equation}\label{eq:searchtrial}
 \alpha_{j+1}=
 \begin{cases}
 2\alpha_j,&u_{j+1}=+\infty,\\
 (\ell_{j+1}+u_{j+1})/2,&u_{j+1}<+\infty.
 \end{cases}
\end{equation}
If $J_k$ is the first accepted index, set $\alpha_k=\alpha_{J_k}$
in \eqref{eq:bfgs}. The bracket is reset at each outer iteration.
Equations \eqref{eq:searchbracket}--\eqref{eq:searchtrial} specify the
particular doubling--bisection rule used in our construction; their
termination along the constructed runs is proved below. All search
comparisons have strict margins on those runs. An accepted step satisfies
weak Wolfe, and therefore
\[
 s_k^Ty_k=\alpha_k\bigl(\phi_k'(\alpha_k)-\phi_k'(0)\bigr)
 \ge (1-c_2)\alpha_k[-\phi_k'(0)]>0.
\]

\subsection{The query clock}
Let $v_j$ list, in their actual order, the objective values at line-search
trial points, including rejected trials. Counting the initial evaluation
adds a finite shift and has no effect below. Define the sharp asymptotic
root factor by
\begin{equation}\label{eq:R}
 \mathcal R(F,X_0,H_0)
 =\limsup_{j\to\infty}|v_j-F_*|^{1/j}.
\end{equation}
When this factor lies in $(0,1)$, the values converge R-linearly: every
larger factor below one gives an eventual geometric bound. The sharp
factor itself need not be the limit of adjacent value ratios. A finite
prefix does not change \eqref{eq:R}. If every tail iteration accepts its
first unit trial, the accepted and query clocks have the same sharp factor.

\subsection{Exact local moduli}
We use the standard metric-regularity terminology of
\citet{DontchevRockafellar2014}. For a set-valued mapping
$T:\R^n\rightrightarrows\R^n$ with $0\in T(0)$, put
$T^{-1}(v)=\{X:v\in T(X)\}$ and
$\dist(v,S)=\inf_{s\in S}\norm{v-s}$, with $\dist(v,\varnothing)=+\infty$.
Metric regularity at $(0,0)$ means that there exist neighborhoods
$U,V$ of zero and $b>0$ such that
\[
 \dist(X,T^{-1}(v))\le b\dist(v,T(X))
 \qquad\text{for all }(X,v)\in U\times V.
\]
The exact modulus $\operatorname{reg}T(0\mid0)$ is the infimum of
such $b$, allowing $U,V$ to vary. Strong metric regularity means that,
for some $U,V$, there is a single-valued map $m:V\to U$ satisfying
\[
 T^{-1}(v)\cap U=\{m(v)\},\quad m(0)=0,\quad
 \norm{m(v)-m(v')}\le b\norm{v-v'}\quad(v,v'\in V).
\]
Its exact modulus is the infimum of $b$ over all such localizations.

Following \citet[Definition~2.1]{DrusvyatskiyLewis2013}, zero is a
tilt-stable local minimizer of $F$ if, for some $\delta>0$, the map
\[
 M_\delta(v)=\mathop{\rm argmin}_{X\in\overline B_\delta(0)}
                   \{F(X)-v^TX\}
\]
is single-valued and Lipschitz near $v=0$, with $M_\delta(0)=\{0\}$.
The exact tilt modulus is the infimum of $b$ such that, for some
$\delta>0$ and a neighborhood $V$ of zero,
$\norm{M_\delta(v)-M_\delta(v')}\le b\norm{v-v'}$ for all $v,v'\in V$,
where singleton values are identified with their elements.

Quadratic growth is used in the sense discussed by
\citet{DrusvyatskiyLewis2013}, and the KL inequality in the sense of
\citet{AttouchBolteSvaiter2013}. At a local minimizer normalized by
$F(0)=0$, we fix the numerical conventions
\begin{equation}\label{eq:moduliconventions}
 F(X)\ge\frac{\kappa}{2}\norm{X}^2,
 \qquad \dist(0,\partial F(X))\ge c\sqrt{F(X)}.
\end{equation}
The exact growth coefficient is the supremum of $\kappa\ge0$ for
which the first inequality holds on some neighborhood of zero. The
exact square-root KL constant is the supremum of $c\ge0$ for which
the second holds on some neighborhood at points with $F(X)>0$.
For $\partial=\parL$, this is the usual exponent-$1/2$ KL inequality:
the desingularizing function $\varphi(s)=2\sqrt{s}/c$ gives
$\varphi'(F(X))\dist(0,\parL F(X))\ge1$ when $c>0$.
Where indicated, we compute the constant separately for $\partial=\parC$
using the same normalization.

Following \citet[Definition~2.2 and inequality~(2.3)]{KongLewis2024}, set
\begin{align}
 \partial_\delta F(X)
 &=\conv\bigcup_{Y\in\overline B_\delta(X)}\parC F(Y),\\
 \Gamma_F(X)&=\inf\{\delta\ge0:
                 \dist(0,\partial_\delta F(X))\le\delta\},\label{eq:Goldstein}\\
 \ggr F(0)&=\sup\{\gamma\ge0:
       \Gamma_F(X)\ge\gamma\norm{X}\text{ near }0\}.
\end{align}
Here $\Gamma_F$ is their Goldstein modulus, while $\ggr F(0)$ denotes
the best local coefficient in their linear-growth inequality.
Finally, following \citet[Definition~1.22]{RockafellarWets1998}, global
proximal maps and Moreau envelopes are defined by
\begin{equation}\label{eq:proxdef}
 \prox_{\lambda F}(v)=\mathop{\rm argmin}_{X\in\R^n}
 \left\{F(X)+\frac{\norm{X-v}^2}{2\lambda}\right\},
 \quad e_\lambda F(v)=\inf_X
 \left\{F(X)+\frac{\norm{X-v}^2}{2\lambda}\right\}.
\end{equation}
The minimization is global even when we evaluate the mapping near zero.

\section{Identical local data and arbitrarily slow linear convergence}\label{sec:main}

The objectives share a local inverse subdifferential and, for each fixed
proximal parameter, a local proximal mapping and Moreau envelope. Their
BFGS factors are determined by the six-step radial multipliers $\rho_m$.

\begin{theorem}[Identical local conditioning and arbitrarily slow BFGS]
\label{thm:main}
There exist an integer $m_0$ and functions $F_m:\R^4\to\R$, $m\ge m_0$,
with the following properties.
\begin{enumerate}[label=\textup{(\roman*)},leftmargin=*]
\item Each $F_m$ is coercive, semialgebraic, nonnegative, and globally
Lipschitz with $\Lip(F_m)<10^{18}$. Its unique global minimizer is zero,
where it is not differentiable. On $B_1(0)$,
\begin{equation}\label{eq:localproduct}
 F_m(w,z)=f_m(w)+az^2,\qquad a=10^{-8},
 \quad \tfrac9{10}\norm{w}\le f_m(w),\quad \Lip(f_m)\le2000,
\end{equation}
where $f_m$ is positively homogeneous and $C^2$ off zero.
\item For either subdifferential $\partial=\parC,\parL$, the inverse has
the common graph localization
\begin{equation}\label{eq:commoninverse}
 (\partial F_m)^{-1}(\xi,\eta)\cap U
   =\{(0,b\eta)\},\qquad b=50{,}000{,}000,
\end{equation}
for a common neighborhood $U$ of zero and all sufficiently small
$(\xi,\eta)$, with $\norm{\xi}<9/10$. The exact local moduli are common to all members:
\begin{center}
\begin{tabular}{lc}
\toprule
Quantity & Exact value\\
\midrule
Metric regularity and strong metric regularity & $b$\\
Tilt-minimizer Lipschitz modulus & $b$\\
Quadratic-growth coefficient in \eqref{eq:moduliconventions} & $2a$\\
Square-root KL constant in \eqref{eq:moduliconventions} & $2\sqrt a=1/5000$\\
Goldstein linear-growth modulus & $1/(1+b)$\\
\bottomrule
\end{tabular}
\end{center}
The growth, KL, and Goldstein inequalities hold on the common ball
$B_{1/4}(0)$.
\item For every fixed $\lambda>0$, the global proximal mappings are
single-valued and identical in a common neighborhood of zero:
\begin{align}
 \prox_{\lambda F_m}(v_w,v_z)
       &=\left(0,\frac{v_z}{1+2a\lambda}\right),\label{eq:commonprox}\\
 e_\lambda F_m(v_w,v_z)
       &=\frac{\norm{v_w}^2}{2\lambda}
          +\frac{av_z^2}{1+2a\lambda}.\label{eq:commonmoreau}
\end{align}
For $\lambda=b$, these identities hold on $B_{1/4}(0)$, and the Hessian
condition number of every envelope there is exactly $2$.
\item For every $m\ge m_0$, there is a nonempty open set
$\mathcal O_m\subset\R^4$ such that BFGS from $X_0\in\mathcal O_m$,
with $H_0=I_4$ and the fixed search of \cref{sec:prelim}, is well defined.
All queries are differentiability points, the iterates converge to zero,
and after a finite prefix every first unit trial is accepted. For every
$X_0\in\mathcal O_m$, the sharp all-query factor is
\begin{equation}\label{eq:factor}
 \mathcal R(F_m,X_0,I_4)=\rho_m^{1/6}\in(0,1),\qquad
 \rho_m=1+\eps_m d_*+O(\eps_m^2),
\end{equation}
where
\[
 \eps_m=\frac{2\tan(\pi/m)}{\norm D},\qquad
 -\frac7{10}<d_*<0,\qquad \norm D>1.
\]
In particular, $\mathcal R(F_m,X_0,I_4)\to1$ as $m\to\infty$.
\end{enumerate}
\end{theorem}

\paragraph{Meaning of arbitrarily slow linear convergence.}
For each fixed $m$, the factor in \eqref{eq:factor} belongs to $(0,1)$,
so the convergence is R-linear. Across the family, however,
\[
 \begin{gathered}
 \text{for every }\bar q\in(0,1),\text{ there exists }m\ge m_0
 \text{ such that}\\
 \bar q<\mathcal R(F_m,X_0,I_4)<1
 \qquad(X_0\in\mathcal O_m).
 \end{gathered}
\]
For this $m$, any geometric bound with factor $\bar q$ and a finite
prefactor fails for arbitrarily late queries. The local data in
parts~(ii) and~(iii) are the same for every $m$. Part~(i) also gives
a common upper bound $10^{18}$ on the global Lipschitz constants.

\begin{corollary}[No uniform factor from the specified data]\label{cor:no-rate}
Let $\mathcal D(F)$ consist of dimension, the common Lipschitz upper bound,
the localized inverse subdifferential in \eqref{eq:commoninverse}, the exact
moduli in \cref{thm:main}, and, at any prescribed fixed proximal parameter,
the local proximal mapping and Moreau envelope. There is no bound
\[
 \mathcal R(F,X_0,I_4)\le Q(\mathcal D(F),c_1,c_2)<1
\]
valid for all the functions and open initial regions in \cref{thm:main}.
The same conclusion applies to any eventual Q-linear factor bound based
only on these data.
\end{corollary}
\begin{proof}
The data on the right are identical across the family. A strictly
subunit common bound contradicts \eqref{eq:factor}. An eventual
Q-linear bound also bounds the asymptotic root factor.
\end{proof}

\begin{remark}[Scope of the common data]
The family varies the angular profiles of the objectives. The data in
\cref{cor:no-rate} leave their angular second derivatives, the normalized
BFGS dynamics, the basin sizes, and the semialgebraic description
complexities unrestricted.
\end{remark}

\section{An attracting angular BFGS cell}\label{sec:cell}

We construct the homogeneous function $f_m$ from six angular profiles, in three steps. We first certify a closed six-step BFGS cell in the tangent model; then we write its exact normalized return map, regularize it at the singular limit $\eps=0$, and show that a fixed point with radial multiplier $\rho_m$ attracts; finally, a semialgebraic cutoff patches the six profiles into one homogeneous function. The finite algebraic cell is certified by rational interval bounds, given in \cref{app:cert}.

\subsection{The tangent cell}
\begin{lemma}[Certified finite algebraic cell]\label{lem:core}
There are algebraic vectors $q_0,\ldots,q_5\in\R^2$ and matrices
$A_0,\ldots,A_5\in\Sp^2$ such that, with indices modulo six,
\begin{equation}\label{eq:tangent}
 s_i=-A_iq_i,\quad y_i=q_{i+1}-q_i,\quad
 A_{i+1}=\upd(A_i,s_i,y_i),\quad A_6=A_0.
\end{equation}
Put $Z_0=0$, $Z_{i+1}=Z_i+s_i$, $D=Z_6$,
$\Delta_i=q_i^TA_iq_i$, and
\begin{equation}\label{eq:Jv}
 J=\sum_{i=0}^5\Delta_i^{-1},\qquad
 v=\sum_{i=0}^5q_i/\Delta_i.
\end{equation}
Every curvature $s_i^Ty_i$ is positive and
$|q_{i+1}^Ts_i/(q_i^Ts_i)|<7/10$. There is an equilibrium
$(\beta_*,\omega_*)$ of
\begin{equation}\label{eq:slow}
 \calV(\beta,\omega)=
 \begin{pmatrix}
 \omega v+D+\beta(\beta^TD)\\
 \omega(\omega J+\beta^TD)
 \end{pmatrix}
\end{equation}
with $\omega_*>0$, $-1<\beta_*^TD/\norm D<0$, and
\begin{equation}\label{eq:armijobudget}
 \alpha_A=-\frac{\beta_*^TD}{\sum_i\Delta_i}>
 \frac{6}{1000}>c_1.
\end{equation}
The tangent position--metric return associated with the common profile
Hessian $Q=(2227/2000)I_2$ has five Schur-stable multipliers. The
quadratic lift with scalar inverse-metric entry $83/100$ has three
additional Schur-stable fast multipliers. Finally,
\[
 \norm D>1,\quad \norm{Z_i}<3.2,\quad
 \norm{Z_i-Z_j-kD}^2>9/100
\]
for distinct lattice classes, and the scalar profiles below satisfy
$|w_i|<10$ and $\norm{q_i-\beta_*}<20$.
\end{lemma}

Define fixed quadratic functions
\begin{equation}\label{eq:profiles}
 \psi_i(Z)=w_i+(q_i-\beta_*)^T(Z-Z_i)
       +\tfrac12(Z-Z_i)^TQ(Z-Z_i),
 \quad
 w_i=-\alpha_A\sum_{j<i}\Delta_j-\beta_*^TZ_i.
\end{equation}
The formal value $w_6$ is zero, equal to $w_0$. These are genuine local
functions, fixed before running the algorithm. The translated terminal
profile is $\psi_0(Z-D)$.

\subsection{Exact normalized dynamics}
In a chart with positive first coordinate write a point $w\in\R^3$ and
its inverse metric as
\begin{equation}\label{eq:chart}
 w=x(1,\eps Z),\qquad H=\eps xK,\qquad
 K=\begin{pmatrix}
 W+\beta^TA\beta&\beta^TA\\ A\beta&A
 \end{pmatrix},\qquad W=\eps\omega.
\end{equation}
For positive $\eps$, $A\succ0$ and $\omega>0$ imply $K\succ0$. The
phase-$i$ objective is $x[1+\eps\psi_i(Z)]$, with physical gradient
\begin{equation}\label{eq:gradient}
 g=(\gamma,\sigma),\qquad
 \sigma=\nabla\psi_i(Z),\quad
 \gamma=1+\eps(\psi_i(Z)-Z^T\nabla\psi_i(Z)).
\end{equation}
A unit step satisfies the exact identities
\begin{equation}\label{eq:localstep}
 S=(U,V)=-Kg,\quad r=1+\eps U,\quad
 Z^+=\frac{Z+V}{r},\quad
 K^+=\frac{\upd(K,S,g^+-g)}{r}.
\end{equation}
The positive scalar factor $\eps x$ cancels in the BFGS update.

Let $e=D/\norm D$ and introduce the rotation
\begin{equation}\label{eq:rotation}
 O_\eps=\begin{pmatrix}
 c&-se^T\\ se&I+(c-1)ee^T
 \end{pmatrix},\quad
 c=\frac{1-\eps^2\norm D^2/4}{1+\eps^2\norm D^2/4},\quad
 s=\frac{\eps\norm D}{1+\eps^2\norm D^2/4}.
\end{equation}
After the sixth transition, the next phase is phase zero in the rotated
chart. For a point with old coordinate $Z$, its new coordinates are
\begin{equation}\label{eq:chartrotate}
 b=c+\eps s e^TZ,\qquad
 \bar Z=\frac{Z+(c-1)e(e^TZ)-(s/\eps)e}{b}.
\end{equation}
Thus the terminal gradient in old coordinates is
$O_\eps g_0(\bar Z)$; the terminal value divided by the old radial
coordinate is $b[1+\eps\psi_0(\bar Z)]$.
After the six updates, transform the metric by
\begin{equation}\label{eq:return}
 \bar K=\frac{O_\eps^TK_6O_\eps}{b},\qquad
 \rho=b\prod_{i=0}^5r_i.
\end{equation}
Extract $A,\beta,W$ from $\bar K$ by its lower-right block, its
cross block, and its Schur complement, respectively. Equations
\eqref{eq:localstep}--\eqref{eq:return} define an eight-dimensional return
$T_\eps$ on $(Z,A_{11},A_{12},A_{22},\beta,\omega)$.

\subsection{Regularization at the singular limit}
At $\eps=0$ the matrix $K$ is singular. We express the return in
Schur coordinates to continue the fixed-point equations through this limit.

\begin{lemma}[Analytic divided residual]\label{lem:regularize}
The map $T_\eps$ and the residual
\begin{equation}\label{eq:divided}
 \mathcal E_\eps=
 \left((Z,A)_{\rm out}-(Z,A),\
 \frac{\beta_{\rm out}-\beta}{\eps},\
 \frac{\omega_{\rm out}-\omega}{\eps}\right)
\end{equation}
extend analytically to $\eps=0$ on a neighborhood of the limiting cell.
\end{lemma}
\begin{proof}
All normalized secant curvatures have positive limits by
\cref{lem:core}. Consequently the inverse-update expression
\eqref{eq:inverse}, the radial divisors, and the tangent inversions are
analytic. Only the Schur-coordinate divisions need attention.
For $W\ne0$, block inversion gives
$(K^{-1})_{00}=1/W$ and $(K^{-1})_{t0}=-\beta/W$. Apply the Hessian
form of BFGS, writing $Y=g^+-g$, $\nu=S^TY$ and $G=g^TKg$. The resulting
identities are
\begin{align}
 W^{\rm raw}&=\frac{W}{1-W\gamma^2/G+WY_0^2/\nu},\label{eq:Wraw}\\
 \beta^{\rm raw}&=
 \frac{\beta+W\gamma\sigma/G-WY_0Y_t/\nu}
 {1-W\gamma^2/G+WY_0^2/\nu}.\label{eq:betaraw}
\end{align}
Their right sides extend analytically through $W=0$. Since every phase
gradient has radial component one at $\eps=0$, $Y_0=O(\eps)$ throughout
a neighborhood of the cell. With $W=\eps\omega$,
$W^{\rm raw}=W(1+O(\eps))$ and
$\beta^{\rm raw}=\beta+O(\eps)$.

For rotation, let $A_{\rm rot}$ be the lower-right block of
$O_\eps^TKO_\eps$. Determinants give the exact identity
\[
 W_{\rm rot}=W\frac{\det A}{\det A_{\rm rot}}.
\]
This is analytic, and its multiplier equals one at $\eps=0$.
The final division by $b$ introduces another analytic factor equal to
one. Hence $W_{\rm out}=\eps\omega F(\eps,\text{state})$ with analytic
$F$ and $F(0,\text{state})=1$. It follows that
$\omega_{\rm out}=\omega+O(\eps)$ analytically on the whole neighborhood.
The corresponding statement for $\beta$ follows from
\eqref{eq:betaraw}. Analytic division by $\eps$ now proves
\eqref{eq:divided}.
\end{proof}

\subsection{The slow field and finite-parameter attraction}
At $\eps=0$, changing $\beta$ by $\delta\beta$ and translating each
phase position by $-Q^{-1}\delta\beta$ preserves the effective tangent
gradient $\sigma+\beta$. Thus the limiting fast fixed family is an exact
translation family; $D,J,v$ in \eqref{eq:Jv} do not change along it.

On this family \eqref{eq:Wraw}--\eqref{eq:betaraw} give, per phase,
\[
 \beta^{\rm raw}-\beta
   =\eps\omega q_i/\Delta_i+O(\eps^2),\qquad
 W^{\rm raw}=\eps\omega+
       \eps^2\omega^2/\Delta_i+O(\eps^3).
\]
The radial division contributes $-\omega\beta^Ts_i$ to the first-order
$\omega$ increment. The inverse rotation contributes
$D+\beta(\beta^TD)$ to the $\beta$ increment and
$2\omega\beta^TD$ to the $\omega$ increment. Summing the six phases
yields exactly the field \eqref{eq:slow}.

Write $d_*=\beta_*^TD$. At equilibrium $\omega_*J=-d_*$. One eigenvalue
of $D\calV(\beta_*,\omega_*)$ is $d_*$. The other two have trace $d_*$
and determinant
\begin{equation}\label{eq:slowdet}
 \norm D^2\left(1-\frac{d_*^2}{\norm D^2}\right)>0.
\end{equation}
All three eigenvalues therefore have negative real parts.
They are also simple: the bounds $-7/10<d_*<0$ and $\norm D>1$
in \cref{app:cert} give the discriminant
$d_*^2-4(\norm D^2-d_*^2)=5d_*^2-4\norm D^2<0$ for the quadratic
factor. Its two nonreal roots are distinct from $d_*$.

Use the adapted fast coordinates
$N=(Z+Q^{-1}(\beta-\beta_*),A-A_0)$. The Jacobian of the divided
residual at zero has block form
\[
 D\mathcal E_0=
 \begin{pmatrix}J_f-I&0\\ *&D\calV\end{pmatrix}.
\]
The fast block is invertible by \cref{lem:core}, and the slow block is
invertible by \eqref{eq:slowdet}. The analytic implicit-function theorem
gives a fixed point of $T_\eps$ for every sufficiently small positive
$\eps$. In adapted coordinates, the off-diagonal blocks of
$DT_\eps$ are $O(\eps)$ and its slow block is
$I+\eps D\calV+O(\eps^2)$. The five fast multipliers remain inside
the unit disk by continuity. To locate the three near one, write
$DT_\eps=\left[\begin{smallmatrix}J_{f,\eps}&B_\eps\\
C_\eps&S_\eps\end{smallmatrix}\right]$ and set $\lambda=1+\eps\nu$.
The fast block $\lambda I-J_{f,\eps}$ is invertible near $\eps=0$
for bounded $\nu$, since $J_{f,0}=J_f$. The Schur
complement of this block in $\lambda I-DT_\eps$, divided by $\eps$,
extends analytically to $\eps=0$ and is
\[
 \frac{\lambda I-S_\eps
             -C_\eps(\lambda I-J_{f,\eps})^{-1}B_\eps}{\eps}
   =\nu I-D\calV+O(\eps).
\]
At $\eps=0$ its determinant has a simple root at each eigenvalue
$\mu_j$ of $D\calV$. The implicit-function theorem gives roots
$\nu_j(\eps)=\mu_j+O(\eps)$, so the slow multipliers are
$\lambda_j=1+\eps\mu_j+O(\eps^2)$. In particular,
$|\lambda_j|^2=1+2\eps\Re\mu_j+O(\eps^2)<1$ for small positive
$\eps$. This proves attraction of the fixed point.

The leading Armijo ratio in phase $i$ is
\[
 \frac{-\beta_*^Ts_i+w_i-w_{i+1}}{\Delta_i}=\alpha_A>c_1.
\]
The strong-Wolfe ratios converge to those of \cref{lem:core}.
Every first unit trial is consequently accepted at the finite fixed
point and throughout a sufficiently small invariant attracting
neighborhood. Finally, \eqref{eq:localstep} and
$b=1+O(\eps^2)$ imply
\begin{equation}\label{eq:rhoexpansion}
 \rho_\eps=1+\eps\beta_*^TD+O(\eps^2)<1.
\end{equation}

\subsection{One globally defined objective}
For integer $m$, set $\eps=\eps_m$ from \cref{thm:main}; then
$O_\eps$ is a rotation through $2\pi/m$ and $O_\eps^m=I$.
Let $\eta_0=1/20$ and choose the fixed $C^2$ semialgebraic cutoff
\begin{equation}\label{eq:cutoff}
 \chi(t)=\begin{cases}
 1,&t\le1/4,\\
 1-10u^3+15u^4-6u^5,
       \quad u=(4t-1)/3,&1/4<t<1,\\
 0,&t\ge1.
 \end{cases}
\end{equation}
For $O_\eps^{-j}w=(x,z)$ with $x>0$, put
\[
 Z=\frac{z}{\eps x},\quad
 L_{ij}(w)=x[1+\eps\psi_i(Z)],\quad
 \chi_{ij}(w)=\chi(\norm{Z-Z_i}^2/\eta_0^2).
\]
Extend each cutoff by zero outside its chart and define
\begin{equation}\label{eq:globalfm}
 f_m(w)=\norm w+
  \sum_{i=0}^5\sum_{j=0}^{m-1}
       \chi_{ij}(w)[L_{ij}(w)-\norm w],\qquad f_m(0)=0.
\end{equation}
For large $m$, these supports are disjoint. Indeed, intersection forces
the relative rotation index, modulo $m$, to remain bounded as
$\eps\to0$. Rescaled center differences converge to
$Z_i-Z_j-kD$, whose norm exceeds $3/10$, whereas the sum of the patch
radii is $1/10$. Large $|k|$ are excluded by
$|k|\norm D-\norm{Z_i}-\norm{Z_j}$. All entries of the finite rotation
are algebraic, so \eqref{eq:globalfm} is semialgebraic for each $m$.

On a support, $\norm Z<3.25$ and, eventually, $\eps\le10^{-3}$.
The profile bounds give
\[
 |L_{ij}(w)-\norm w|\le13\eps\norm w,\quad
 \norm{\nabla L_{ij}}<22,\quad
 \norm{\nabla\chi_{ij}}\le\frac{110}{\eps\norm w}.
\]
Since at most one summand is active,
\begin{equation}\label{eq:sharpbounds}
 f_m(w)\ge\tfrac9{10}\norm w,\qquad
 \norm{\nabla f_m(w)}<2000\quad(w\ne0).
\end{equation}
Line integration proves the global Lipschitz bound. The cutoff joins
make $f_m$ $C^2$ off zero, and positive homogeneity and positivity make
zero its unique, nonsmooth global minimizer. On each inner patch, \eqref{eq:globalfm} agrees with its prescribed
profile, so the six phase updates are BFGS updates for $f_m$.

On an attracting orbit, the errors in the logarithms of successive
six-step radial multipliers are summable. Hence
$f_m(w_{6k+i})\sim C_i\rho_m^k$ for $0\le i<6$, with $C_i>0$.
This proves the sharp factor $\rho_m^{1/6}$ for the three-dimensional
base on an open point--matrix basin.

\section{A quadratic lift and initialization from the identity}\label{sec:lift}

We first prove attraction in the transverse directions introduced by the
quadratic lift. We then construct a finite sequence of accepted steps
that takes the identity metric into the attracting basin.

\subsection{Full-dimensional attraction of the lift}
First consider $G_m(w,z)=f_m(w)+z^2$. On the invariant orbit $z=0$,
take the inverse metric $\diag(\eps xK,h)$ with $h=83/100$.
A transverse perturbation consists of the cross block $b\in\R^3$
and the scalar coordinate $z$. With $S=-Kg$, $Y=g^+-g$,
$\nu=S^TY$, differentiation of \eqref{eq:inverse} gives
\begin{align}
 u&=-g^Tb-2hz, & z^+&=z+u,\label{eq:liftstep}\\
 b^+&=(I-SY^T/\nu)b+Vu,
 & V&=-\frac{KY}{\nu}
       +\left(1-2h+\frac{Y^TKY}{\nu}\right)\frac S\nu.
                                                        \label{eq:liftb}
\end{align}
After six physical updates the normalized transverse return is
\begin{equation}\label{eq:liftreturn}
 T_\eps^\perp=\rho_\eps^{-1/2}
       \diag(O_\eps^T,1)L_5\cdots L_0,
\end{equation}
where $L_i$ is the four-dimensional matrix in
\eqref{eq:liftstep}--\eqref{eq:liftb}.

At $\eps=0$, all phase matrices share the left and right unit
eigenvectors
\[
 \ell=(1,-\beta_*^T,0),\qquad
 r=(e_0,-1/(2h)),\qquad \ell r=1.
\]
The remaining three eigenvalues are Schur stable by \cref{lem:core}.
To differentiate the simple unit multiplier, put
$U=[\beta_*^T;I_2]$. At zero, $S$ and $V$ belong to $\range U$.
Differentiating $(L_i-I)r$ produces in its first three coordinates a
vector in this range, which $\ell$ annihilates. This holds for arbitrary
derivatives of the finite-parameter cell branch. Thus only the final
rotation and dilation in \eqref{eq:liftreturn} contribute. Their
contributions are $d_*$ and $-d_*/2$, respectively, so
\begin{equation}\label{eq:liftderivative}
 \lambda_\perp(\eps)=1+\tfrac12d_*\eps+O(\eps^2).
\end{equation}
All four transverse modes are strictly stable for small positive $\eps$.

Weighted homogeneity is exact:
$G_m(rw,\sqrt r\,z)=rG_m(w,z)$. The compatible metric scaling is
$H_{ww}\mapsto rH_{ww}$, $b\mapsto\sqrt r\,b$, and $h\mapsto h$.
Use normalized coordinates $z=\sqrt x\,\zeta$,
$b=\sqrt x\,\widehat b$, together with the eight base coordinates.
There are thirteen normalized coordinates, including $h$, and fourteen
physical point--matrix coordinates after restoring $x>0$.
The fixed points form a line parameterized by $h$ near $83/100$.
Its twelve normal multipliers are strictly stable.

For completeness, this fixed line has an elementary open-basin argument.
In local coordinates $(y,h)$, its return has form
\[
 (y,h)\longmapsto(P(y,h),h+E(y,h)),\qquad P(0,h)=0.
\]
Reflection $(z,b)\mapsto(-z,-b)$ and exact preservation of $h$ when
$z=b=0$ give $|E(y,h)|\le C\norm y^2$. Choose an equivalent norm in
which the normal derivative at $h=83/100$ is a strict contraction.
After shrinking the neighborhoods, $\norm{P(y,h)}\le q\norm y$ for
some $q<1$, uniformly on a small $h$ interval. If the initial normal
error is sufficiently small, $C\norm{y_0}^2/(1-q^2)$ is less than
the distance to the boundary of that interval. Normal errors then
decay geometrically and the center drift is summable. Positive
definiteness and strict line-search margins persist. This proves a
full-dimensional open basin.

Let $x_k$ be the radial coordinate at the start of block $k$ of
six updates, and let $R_m(y,h)$ be the corresponding six-step radial
multiplier. It is smooth and equals $\rho_m\in(0,1)$ along the
entire fixed line. Uniformly on a smaller neighborhood,
\[
 \log R_m(y_k,h_k)=\log\rho_m+O(\norm{y_k})
                  =\log\rho_m+O(q^k).
\]
Thus $x_k/\rho_m^k$ tends to a positive limit by summing the
logarithmic errors. For each phase $i=0,\ldots,5$, the radial
coordinate divided by $x_k$ tends to a positive limit, by
continuity of the first $i$ phase maps. Their normalized
objective values also tend to positive limits: the homogeneous
part is positive at each limiting phase, and the quadratic
contribution divided by the phase radial coordinate is
$\zeta_i^2\to0$. Consequently the objective values at the six
phases have the asymptotics $C_i\rho_m^k$ with $C_i>0$.
The radial coordinates tend to zero, and the bounded phase shapes
and normalized transverse coordinates imply convergence of the
physical iterates to zero.

\subsection{A globally Lipschitz scalar completion}
For $a>0$, let $t=|z|$ and define
\begin{equation}\label{eq:ha}
 h_a(z)=a\begin{cases}
 t^2,&0\le t\le1,\\
 1+2v+v^2-\frac23v^3+\frac16v^4,
             \quad v=t-1,&1<t<2,\\
 \frac72+\frac83(t-2),&t\ge2.
 \end{cases}
\end{equation}
It is $C^2$, semialgebraic, coercive, positive off zero, and
$8a/3$-Lipschitz. The substitution $v=\sqrt a\,z$ identifies the
local objective $f_m(w)+az^2$ with the preceding lift. Inverse metrics
transform by $H_{vv}=aH_{zz}$. For $a=10^{-8}$, the stable scalar
entry is therefore
\begin{equation}\label{eq:hentry}
 H_{zz}=\frac{83}{100a}=83000000.
\end{equation}
We now restrict the basin so that the completed objective realizes
the quadratic dynamics at every tail trial. Fix $m$ and a finite
upper bound $x_{\max}$ for the initial block radius. By shrinking
the normalized neighborhood in the open-basin argument, ensure
$R_m(y,h)\le r_m<1$ and bound all six phase radii by $M_m x_k$ for
some finite $M_m\ge1$. This is possible by continuity of the finitely
many phase maps on a compact neighborhood of the fixed line.
The normalized transverse coordinate of each phase in the
rescaled variable $v$ vanishes on that line. Shrink the neighborhood
further so that all these coordinates satisfy
$|\zeta_i|<\sqrt{a/(M_m x_{\max})}$. The normal contraction and
summable center drift keep the block states in this neighborhood
when started sufficiently close to the fixed line. Since
$x_k\le x_{\max}$, every phase then has
\[
 |z|=\frac{\sqrt{x_{\rm phase}}\,|\zeta_i|}{\sqrt a}<1.
\]
Strict line-search margins make the first unit trial at each phase
the next iterate, including across block boundaries. Hence this
estimate holds at every tail trial, and the values and gradients
of the completed objective there equal those of the quadratic lift.

\subsection{A finite entrance into the angular basin}
\begin{lemma}[Three-dimensional entrance]\label{lem:baseentry}
For every sufficiently large $m$, the homogeneous $f_m$ can be modified
outside $B_1(0)$ to a coercive semialgebraic function $\widetilde f_m$,
with $\widetilde f_m\ge f_m$ and $\Lip(\widetilde f_m)<10^9$, so that
three BFGS updates from $I_3$ enter the attracting cell basin. The accepted
lengths are $1,q,1/4$, where $q>0$ is dyadic. All search guards are
strict, and the modifications miss every future cell patch. The initial
gradient has norm between $1$ and $100$.
\end{lemma}
The proof is given in \cref{app:baseentry}. In brief, three conjugate
secants target a positive definite matrix in the basin. A small change
of its Schur parameter makes the second accepted length dyadic, while
radial scaling makes the first length one. A bounded-gradient Hermite
interpolant realizes the entire finite bisection word, including its
rejected queries. The entrance patches escape to infinity as
$\eps_m\to0$, so a common neighborhood of the minimizer is untouched.

Apply the lemma in the plane $z=0$ to
$F_{\rm old}(w,z)=\widetilde f_m(w)+h_a(z)$, starting from
$\diag(I_3,83{,}000{,}000)$. The phase-zero endpoint in
\cref{app:baseentry} has radius $a_e/\eps<10/\eps$ for small
$\eps$. For this $m$, choose $x_{\max}=10/\eps$ above. The
Schur parameter of the entrance endpoint may be taken arbitrarily
close to the cell value, since the image of every sufficiently
small parameter interval contains a dyadic step. Thus the endpoint
can be chosen inside the smaller lifted basin just constructed.
The three-dimensional entrance patches miss all its future angular
patches. Three additional BFGS updates take the identity matrix to the
initial matrix required by this entrance.

\begin{lemma}[Exact scalar-metric entrance]\label{lem:scalarentry}
There is a positive semialgebraic modification of $F_{\rm old}$,
supported outside $|z|<1$, which realizes three BFGS updates from $I_4$
to the initial point and gradient of the old entrance, with inverse
metric $\diag(I_3,83{,}000{,}000)$. Its accepted lengths are
$2,2^{24},1$, and the respective numbers of trials are $2,25,1$.
All search guards are strict. The modified objective is globally
Lipschitz with constant less than $10^{18}$ and is everywhere at least
$F_{\rm old}$.
\end{lemma}
\begin{proof}
Let $W$ be the old starting point, $g=\nabla\widetilde f_m(W)$,
$M=\norm g$, $e=g/M$, and $V_0=\widetilde f_m(W)$. Write plane
coordinates $(\xi,z)$ for $(W+\xi e,z)$ and set
\[
 h=83{,}000{,}000,\quad q_s=2^{24},\quad
 c=1-2q_s/h\in(1/2,3/5).
\]
Prescribe four states by
\begin{center}
\begin{tabular}{ccc}
\toprule
$j$ & $(\xi_j,z_j)$ & plane gradient $g_j$\\
\midrule
0 & $(-2M/c,-(h+2)M/c)$ & $(-M/c,-M/c)$\\
1 & $(0,-hM/c)$ & $(M/c,-M/c)$\\
2 & $(0,-hM)$ & $(M,-M)$\\
3 & $(0,0)$ & $(M,0)$\\
\bottomrule
\end{tabular}
\end{center}
Direct substitution in \eqref{eq:inverse} with lengths $2,q_s,1$
gives successively
\[
 H_1=\begin{pmatrix}1&1\\1&3\end{pmatrix},\quad
 H_2=\begin{pmatrix}1&1\\1&h+1\end{pmatrix},\quad
 H_3=\begin{pmatrix}1&0\\0&h\end{pmatrix}.
\]
The other two coordinates retain identity. Curvatures are positive,
and the accepted directional derivative ratios are $0,c,0$.

Set $D_s=2M^2/c^2$, $D_2=hM^2$, $K_s=10^{15}$ and assign values
\[
 V_3=V_0,\quad V_2=V_0+K_s+D_2/2,\quad
 V_1=V_2+q_sD_s/2,\quad V_{\rm start}=V_1+D_s.
\]
The first unit trial has value $V_{\rm start}-D_s/2$ and unchanged
gradient $g_0$: Armijo passes and curvature fails. The doubled trial
accepts state~1. During the second search, the trials $2^j$,
$0\le j<24$, have gradient $g_1$ and value $V_1-2^jD_s/2$.
They pass Armijo, fail curvature, and force doubling. At $2^{24}$,
state~2 passes both tests. The third unit trial accepts state~3.

These 28 new nodes have $z\le-hM$ and pairwise separation greater than
one. On radius-$1/10$ disjoint balls, use the cutoff \eqref{eq:cutoff}
to replace $F_{\rm old}$ by the assigned affine jets $J_j$:
\begin{equation}\label{eq:finalpatch}
 F_m(X)=F_{\rm old}(X)+\sum_{j=1}^{28}
 \chi(100\norm{X-X_j}^2)[J_j(X)-F_{\rm old}(X)].
\end{equation}
The balls miss $|z|<1$. Using $1\le M\le100$ gives, on their supports,
$\norm{w-W}<401$, $|z|<2\cdot10^{10}$, and $\norm{g_j}<300$.
Consequently $|F_{\rm old}-V_0|<5\cdot10^{11}$, while each jet
has value at least $V_0+K_s-30$. Thus $J_j>F_{\rm old}$ on its
support. At most one patch is active, its cutoff gradient is at most
$50$, and $|J_j-F_{\rm old}|<3K_s$. These bounds give
$\Lip(F_m)<10^{18}$ and $F_m\ge F_{\rm old}$.
\end{proof}

The two entrances together give six accepted updates from $I_4$.
Strict finite search guards and continuity of BFGS make their itinerary
locally constant. Their endpoint belongs to a full-dimensional attracting
basin, so an open set of initial points with the \emph{same fixed matrix}
$I_4$ also enters it. The global patches preserve the unique minimizer
and agree with \eqref{eq:localproduct} on $B_1(0)$. Along every
such tail, the patches are inactive and the objective values in
phase $i$ are asymptotic to $C_i\rho_m^k$. Because every first unit
trial is accepted, there is exactly one query per update after
the finite prefix. Taking the roots in \eqref{eq:R} gives the
same sharp factor $\rho_m^{1/6}$ on the entire open set. This
proves parts~(i) and~(iv) of \cref{thm:main}.

\section{The common local variational geometry}\label{sec:geometry}

Near zero the objective has a sharp homogeneous term in $w$ and a
quadratic term in $z$. For small subgradient residuals, the first term
forces $w=0$. The scalar quadratic then determines the local inverse.

\subsection{Stationary inverses, growth, and slope}
\begin{proposition}\label{prop:inverse}
Suppose that, near zero,
$F(w,z)=f(w)+az^2$, where $a>0$, $f(0)=0$, and $f$ is positively
homogeneous of degree one and $L$-Lipschitz on that neighborhood.
Suppose also that $f(w)\ge\mu\norm w$ there, for $0<\mu\le L$.
For either $\partial=\parC,\parL$, its inverse localized at $(0,0)$ is
\begin{equation}\label{eq:inversegeneral}
 (\partial F)^{-1}(\xi,\eta)
       =\{(0,\eta/(2a))\}\quad(\norm\xi<\mu)
\end{equation}
whenever both sides are localized sufficiently near zero. The exact
metric-regularity, strong metric-regularity, and tilt moduli are $1/(2a)$.
The exact quadratic-growth coefficient is $2a$, and the exact square-root
KL constant is $2\sqrt a$.
\end{proposition}
\begin{proof}
Since $f(0)=0$, the Lipschitz bound gives $f(w)\le L\norm w$.
At differentiability points, homogeneity gives
$\nabla f(w)^Tw=f(w)$, while $L$-Lipschitz continuity gives
$\norm{\nabla f(w)}\le L$. Taking limits and convex combinations yields
\begin{equation}\label{eq:eulerclarke}
 q^Tw=f(w),\qquad\norm q\le L
       \quad(q\in\parC f(w)).
\end{equation}
For $w\ne0$, this implies $\norm q\ge\mu$. On the other hand,
$\mu\B\subset\widehat\partial f(0)$, since
$f(w)-\xi^Tw\ge0$ for $\norm\xi\le\mu$. The product rule with a
smooth quadratic proves \eqref{eq:inversegeneral} for both
subdifferentials. Its single-valued localization has exact Lipschitz
constant $1/(2a)$, as witnessed by varying $\eta$ on the axis. The
inverse-Lipschitz characterization of metric regularity gives the same
exact regularity modulus. Direct minimization of
$f(w)-\xi^Tw+az^2-\eta z$ gives the identical tilt-minimizer map.

For sufficiently small $\norm w$, $\mu\norm w\ge a\norm w^2$,
so $F\ge a\norm{(w,z)}^2$. Equality on $w=0$ makes $2a$ exact.
For $w\ne0$,
\[
 \dist(0,\partial F(w,z))^2\ge\mu^2+4a^2z^2
       \ge4af(w)+4a^2z^2=4aF(w,z)
\]
after shrinking the neighborhood until $4aL\norm w\le\mu^2$.
On $w=0$ the distance is $2a|z|$, so the constant $2\sqrt a$ is
attained and exact.
\end{proof}

The functions constructed in \cref{sec:cell} satisfy the
Lipschitz bound $\Lip(f_m)\le2000$, in addition to the sharp lower
bound. The entrance patches miss $B_1$, so the hypotheses above hold
with $(\mu,L,a)=(9/10,2000,10^{-8})$ on that common ball. The displayed
growth and KL estimates hold on $B_{1/4}$. The graph localization is
uniform as well, because the product formula holds on $B_1$.

\subsection{An exact Goldstein-growth calibration}
\begin{proposition}\label{prop:goldstein}
Under the assumptions of \cref{prop:inverse}, with $L$ denoting the
Lipschitz bound for $f$, put
$b=(2a)^{-1}$. If
\begin{equation}\label{eq:saturation}
 (1+b)\left(\frac\mu{\mu+L}\right)^2>1,
\end{equation}
then
\begin{equation}\label{eq:ggrvalue}
 \ggr F(0)=\frac1{1+b}.
\end{equation}
The exact constant is valid on a common neighborhood for a family sharing
$\mu,L,a$ and a common product neighborhood.
\end{proposition}
\begin{proof}
Let $X=(w,z)$, and let a sufficiently small feasible radius $\delta>0$
in \eqref{eq:Goldstein} admit
\[
 q=\sum_i\lambda_i(q_i,2a\zeta_i),\quad \norm q\le\delta,
 \quad q_i\in\parC f(u_i),\quad
 \norm{(u_i-w,\zeta_i-z)}\le\delta,
\]
where $\lambda_i\ge0$ and $\sum_i\lambda_i=1$. Compactness of local
subgradient hulls and Carath\'eodory's theorem justify a finite
representation. Let
$A=\sum_i\lambda_i\norm{u_i-w}$ and
$\bar\zeta=\sum_i\lambda_i\zeta_i$. Equation
\eqref{eq:eulerclarke} gives
\[
 q_w^Tw\ge\mu\norm w-(\mu+L)A.
\]
Since $q_w^Tw\le\delta\norm w$, it follows that
\begin{equation}\label{eq:Adelta}
 A\ge d_\delta\norm w,\qquad
 d_\delta=\frac{\mu-\delta}{\mu+L}.
\end{equation}
The \emph{joint} sampling-ball constraint gives
\[
 A^2+(\bar\zeta-z)^2\le\delta^2,
 \qquad |\bar\zeta|\le b\delta.
\]
Hence
\begin{equation}\label{eq:zdelta}
 |z|\le b\delta+\sqrt{\delta^2-d_\delta^2\norm w^2}.
\end{equation}
For $t=\sqrt{1-d_\delta^2\norm w^2/\delta^2}\in[0,1]$, this yields
\[
 \frac{\norm X^2}{\delta^2}
 \le d_\delta^{-2}+b^2+2bt+(1-d_\delta^{-2})t^2.
\]
The right side is increasing on $[0,1]$ whenever
$(1+b)d_\delta^2\ge1$, and its value at one is $(1+b)^2$.
Condition \eqref{eq:saturation} ensures this for all sufficiently small
$\delta$. Thus every sufficiently small feasible radius satisfies
$\delta\ge\norm X/(1+b)$. Since $0\in\parC F(0)$, we have
$\Gamma_F(X)\le\norm X$, and all relevant sampling balls remain in
the product neighborhood when $X$ is small. Taking the infimum proves
the lower bound in \eqref{eq:ggrvalue}.

For $X=(0,z)$, choose $\delta=|z|/(1+b)$ and the sample
$Y=(0,z-\operatorname{sign}(z)\delta)$. Its subdifferential contains
$(0,2a[z-\operatorname{sign}(z)\delta])$, whose norm equals $\delta$.
This gives $\Gamma_F(0,z)=|z|/(1+b)$ and proves exactness.
\end{proof}

The estimate $\norm q\le L$ for every sampled subgradient uses the
Lipschitz bound on differences $|f(w)-f(w')|$.

The Goldstein inequality in \cref{thm:main}(ii) holds throughout
$B_{1/4}$. For $X$ in this ball, the radius $\norm X$ is feasible
and all sampling points with radius at most $\norm X$ belong to
$B_{1/2}$. The estimate $(1+b)d_\delta^2>1$ holds for
$0\le\delta\le1/2$ because $d_\delta\ge d_{1/2}=4/20009>1/6000$
and $1+b>6000^2$. Thus the proof of \cref{prop:goldstein} applies
at every such $X$.

\subsection{Identical global proximal maps near the minimizer}
\begin{lemma}\label{lem:prox}
Let $F_m\ge0$ globally, $F_m(0)=0$, and suppose on a common $B_R$ that
$F_m(w,z)=f_m(w)+az^2$ with $f_m(w)\ge\mu\norm w$.
For every fixed $\lambda>0$, the identities
\eqref{eq:commonprox}--\eqref{eq:commonmoreau} hold whenever
\[
 \norm v<\min\{R/4,\lambda\mu/2\}.
\]
No convexity assumption is required.
\end{lemma}
\begin{proof}
The proximal objective at zero is $\norm v^2/(2\lambda)$. At any
$X\notin B_R$, nonnegativity gives a value at least
$(R-\norm v)^2/(2\lambda)$, which is strictly larger. Thus distant
points cannot be global minimizers. Inside $B_R$,
\[
 f_m(w)+\frac{\norm{w-v_w}^2-\norm{v_w}^2}{2\lambda}
 \ge\left(\mu-\frac{\norm{v_w}}\lambda\right)\norm w
       +\frac{\norm w^2}{2\lambda}.
\]
It is strictly positive for $w\ne0$. The remaining scalar quadratic
is uniquely minimized at $z=v_z/(1+2a\lambda)$, which lies inside
$B_R$. This proves global uniqueness and \eqref{eq:commonprox};
substitution gives \eqref{eq:commonmoreau}.
\end{proof}

Apply the lemma with $R=1$ and $\lambda=b$. On $B_{1/4}$,
\[
 e_bF_m(v)=10^{-8}\norm{v_w}^2+\tfrac12\,10^{-8}v_z^2.
\]
Its Hessian has eigenvalues $2\cdot10^{-8}$ in three directions and
$10^{-8}$ in one direction. Its exact condition number is two.
This completes the proof of \cref{thm:main}.

\begin{remark}
The envelope Hessian depends only on $a$ and $b$. The BFGS secants
for $F_m$ also sample the angular gradients of $f_m$.
\end{remark}

\section{Discussion}\label{sec:discussion}

The product structure in \eqref{eq:localproduct} explains how the
objectives can have the same local data and different BFGS rates. Small
subgradient residuals occur only on the quadratic axis $w=0$. On that
axis the inverse subdifferential depends only on the quadratic coefficient.
The BFGS iterates approach the origin off the axis, where successive
gradient differences depend on the angular profile of $f_m$.

\subsection{Conclusions and future directions}
With $H_0=I_4$ and the same Armijo--strong-Wolfe search, each objective
has a nonempty open set of starting points with sharp per-query factor
$\rho_m^{1/6}$ (\cref{thm:main}). This factor approaches one even though
the exact local moduli agree and the common Moreau envelope at $\lambda=b$
has Hessian condition number two.

Which bounds on angular gradient variation would guarantee radial
contraction uniformly over the resulting BFGS secant pairs? Attraction of the normalized state
to the six-phase orbit can coexist with a radial multiplier $\rho_m$
arbitrarily close to one. A rate theorem could seek conditions on the
objective and search that guarantee a uniform relative decrease in
objective error over blocks of steps, including for trajectories
without a periodic structure.

Can the factors approach one while the specified data
remain fixed in a convex family or a family of uniformly bounded
semialgebraic description complexity? One can also ask whether a single
objective, with the same search and $H_0=I_4$, can exhibit factors
arbitrarily close to one on different open sets of initial points.
Finally, extending the construction to a fixed weak-Wolfe search would
require controlling which trial is accepted first, since a different
accepted trial changes the secant pair and the subsequent BFGS matrices.

\appendix
\section{The finite algebraic certificate}\label{app:cert}

We certify exact closure of the six-step matrix recurrence, stability
of the tangent and lift returns, and separation of the angular
patches in \cref{lem:core}. The checks use interval arithmetic with
rational endpoints rounded outward \citep{Rump2010}.

\subsection{Rational input and root isolation}
Let $\widehat q_i$ be the rows of the following table, divided by
$10^{15}$:
\begin{center}
\begin{tabular}{crr}
\toprule
$i$ & $10^{15}(\widehat q_i)_1$ & $10^{15}(\widehat q_i)_2$\\
\midrule
0 & $1000000000000000$ & $0$\\
1 & $272784393851237$ & $600609149662888$\\
2 & $-828750486453038$ & $615668221941549$\\
3 & $-976324596546249$ & $203074318125335$\\
4 & $-747051335362956$ & $-707149582457473$\\
5 & $592291748949418$ & $-902894144084051$\\
\bottomrule
\end{tabular}
\end{center}
To close the matrix recurrence after six steps, vary the scalar
$\lambda$ in $\lambda\widehat q_1$ and the entries $b_0,d_0$ of
$\widehat A_0=\left[\begin{smallmatrix}1&b_0\\b_0&d_0\end{smallmatrix}\right]$.
Use the other five gradients from the table in \eqref{eq:tangent}.
The three independent entries of $\widehat A_6-\widehat A_0$ form
the rational residual $P(b_0,d_0,\lambda)$.

\begin{proposition}[Certified root of the six-step residual]
\label{prop:certified-root}
Let $c$ be the rational center in the verification supplement and
$\mathcal B=c+[-r,r]^3$, where $r=10^{-35}$. The residual $P$ is
well defined on $\mathcal B$ and has exactly one zero there.
\end{proposition}
\begin{proof}
Set $T(x)=x-CP(x)$, where $C$ is the rational approximation to
$DP(c)^{-1}$ supplied with $c$. On $\mathcal B$, interval evaluation
separates the denominators of $P$ from zero and gives
\begin{equation}\label{eq:newtontest}
 \norm{CP(c)}_\infty\le\frac r4,\qquad
 \sup_{x\in\mathcal B}\norm{I-CDP(x)}_\infty\le\frac12,
\end{equation}
where the matrix norm is induced by the vector maximum norm. The
second bound makes $T$ Lipschitz with constant at most $1/2$ on
$\mathcal B$. For every $x\in\mathcal B$,
\[
 \norm{T(x)-c}_\infty\le \tfrac12\norm{x-c}_\infty+\tfrac r4
 \le \tfrac{3r}{4}.
\]
The contraction mapping theorem gives a unique fixed point in
$\mathcal B$. The derivative bound at $c$ also makes $CDP(c)$
invertible, so $C$ is invertible and the fixed point is the unique
zero of $P$ in $\mathcal B$.
\end{proof}

At this zero, $\widehat A_6=\widehat A_0$. Set
$q_i=17\widehat q_i$ and $A_i=\widehat A_i/17$. This scaling preserves
the steps and nodes and changes the common profile Hessian from
$(131/2000)I_2$ to $(2227/2000)I_2$.

\subsection{Certified stability and geometric bounds}
The tangent return has five multipliers in the open unit disk.
To check them, form the characteristic polynomial of the derivative
of the return. The return takes six unit BFGS steps with phase
gradients $q_i+Q(Z-Z_i)$ and subtracts $D$ from the terminal position.

For a real polynomial $p(z)=a_0z^d+\cdots+a_d$, with $a_0>0$, the
Schur recursion first verifies $a_0-a_d>0$ and $a_0+a_d>0$, then
replaces it by the degree-$(d-1)$ polynomial with coefficients
\[
 a_0a_i-a_da_{d-i},\qquad 0\le i<d,
\]
and normalizes its leading coefficient to one. The roots lie in the
open unit disk when both tests pass at each degree. Interval evaluation
gives positive lower bounds for both tests at every degree of the
tangent characteristic polynomial.

For the slow equilibrium, put $e=D/\norm D$ and
\[
 b_\parallel=\frac{v^Te+\sqrt{(v^Te)^2-4J^2}}{2J},\qquad
 \omega_*=-\frac{\norm D\,b_\parallel}{J},\qquad
 \beta_*=\frac{v+D/\omega_*}{J}.
\]
The interval bounds $(v^Te)^2-4J^2>0$ and $-1<b_\parallel<0$
give a real pair with $\omega_*>0$. Substituting the pair in
\eqref{eq:slow} gives zero. The bound $-7/10<d_*=\beta_*^TD<0$
then enters the slow stability proof in \cref{sec:cell}.

The limiting lift return has three multipliers in the open unit
disk on the invariant subspace $b=U\widetilde b$, where
$U=[\beta_*^T;I_2]$. With $h=83/100$ and $\nu_i=s_i^Ty_i$,
the phase matrix in $(\widetilde b,z)$ coordinates is
\[
 \begin{pmatrix}
 I-s_iy_i^T/\nu_i-v_iq_i^T&-2hv_i\\
 -q_i^T&1-2h
 \end{pmatrix},\quad
 v_i=-\frac{A_iy_i}{\nu_i}
    +\left(1-2h+\frac{y_i^TA_iy_i}{\nu_i}\right)\frac{s_i}{\nu_i}.
\]
Both Schur tests have positive interval lower bounds at every
degree for the characteristic polynomial of the six-phase product.
Equation~\eqref{eq:liftderivative} gives the first-order variation of
the fourth multiplier, which equals one at the limit.

The remaining certified bounds are
\[
 A_i\succ0,\qquad s_i^Ty_i>0,\qquad
 \left|\frac{q_{i+1}^Ts_i}{q_i^Ts_i}\right|<\frac7{10},
 \qquad \alpha_A>\frac6{1000}>c_1,
\]
\[
 \norm D>1,\qquad \max_{0\le i<6}\norm{Z_i}<3.2,\qquad
 |w_i|<10,\qquad \norm{q_i-\beta_*}<20,
\]
and, for distinct lattice classes,
\[
 \norm{Z_i-Z_j-kD}^2>\frac9{100}\qquad(|k|\le7).
\]
For $|k|\ge8$, the inequality
\[
 \norm{Z_i-Z_j-kD}
 \ge |k|\norm D-\norm{Z_i}-\norm{Z_j}>1.6
\]
completes the separation estimate.

The directory \texttt{verification/} in the source archive contains
the exact center, radius, and preconditioner. Run
\texttt{python3 replay.py} there to verify the finite inequalities in
this appendix and \cref{app:baseentry}.

\section{The three-dimensional entrance}\label{app:baseentry}

We prove \cref{lem:baseentry} using a finite conjugate-secant construction,
then realize all accepted and rejected data by a single scalar function.

\subsection{Conjugate secants and a canonical step length}
Let $B\succ0$ and suppose $g,Bg$ are independent. Choose $u\ne0$
orthogonal to both, with $u,Bu$ independent. Use the quadratic gradient
model $y_j=Bs_j$ and start with gradient $u$ and inverse metric $I_3$.
Write $r_1,r_2$ for the gradients after two exact line searches.
The first direction is $-u$, so $r_1$ is a nonzero vector in
$\operatorname{span}\{u,Bu\}$ orthogonal to $u$. The inverse BFGS
formula gives
$H_1r_1=r_1+(\norm{r_1}^2/\norm u^2)u$. The second direction is
$B$-conjugate to the first by the first secant equation and
$r_1^Tu=0$. The two directions span $g^\perp$, and exact line search and
conjugacy imply $r_2\perp g^\perp$. If $r_2=0$, the second direction
$p_1$ would satisfy $Bp_1\in g^\perp$. But $p_1,u$ span $g^\perp$, and
the projection of $Bg$ onto $g^\perp$ is nonzero and orthogonal to $u$.
Hence $g^TBp_1\ne0$, a contradiction.

An inverse BFGS update for $(s_j,Bs_j)$ preserves every earlier
secant $H(Bs_i)=s_i$ for which $s_i^TBs_j=0$, by direct substitution
in \eqref{eq:inverse}. Thus $H_2g$ is orthogonal to $Bs_0,Bs_1$ and
is a multiple of $B^{-1}g$. Also $g^Ts_0=g^Ts_1=0$, so applying
\eqref{eq:inverse} twice gives $g^TH_2g=\norm g^2$. Consequently
\[
 H_2g=\kappa B^{-1}g,\qquad
 \kappa=\frac{\norm g^2}{g^TB^{-1}g}.
\]
Writing $r_2=\lambda g$, multiply the initial gradient by
$1/(c\lambda)$ for $0<c<1$. The first two steps and gradients scale
by the same factor, leaving their lengths and inverse BFGS matrices
unchanged. The gradient before the third step is then $g/c$. Taking
length $(1-c)/\kappa$ yields gradient $g$ and a third direction
$B$-conjugate to both earlier directions. All three secants are
independent and retained in $H_3$, so $H_3=B^{-1}$. The ratios of the
accepted directional derivatives to the starting ones are $0,0,c$.

We now tune the second step length to a dyadic trial of the fixed search.
Take the phase-zero finite cell shape and vary only its Schur parameter:
\[
 K_\delta=\begin{pmatrix}
 \delta+\beta^TA\beta&\beta^TA\\ A\beta&A
 \end{pmatrix},\qquad
 B_{\rm raw}(\delta)=K_\delta^{-1}=\delta^{-1}nn^T+C,
\]
where $n=(1,-\beta)$ and $C=\diag(0,A^{-1})$.
For the actual phase gradient $g$, set
\begin{equation}\label{eq:entryparameter}
 u=g\times\bigl(n(n^Tg)+\delta Cg\bigr),\quad
 a_e=\frac{u^TB_{\rm raw}u}{u^Tu},\quad
 B=B_{\rm raw}/a_e.
\end{equation}
The first exact line minimizer is then one. The physical phase point
is radially scaled to $x_*=(a_e/\eps)\bar x$, so its desired inverse
metric is $a_eK_\delta$. This is a state in the cell basin if
$\delta$ is sufficiently close to the cell value $\delta_*=\eps\omega$.

The apparent singularity in \eqref{eq:entryparameter} is removable.
Writing
\[
 u=u_0+\delta u_1,\quad
 u_0=(n^Tg)(g\times n),\quad u_1=g\times Cg,
\]
we have $n^Tu_0=0$ and
$B_{\rm raw}u=n(n^Tu_1)+Cu_0+\delta Cu_1$.
Consequently $a_e$ extends rationally to $\delta=0$.
With
\[
 r_1=u-B_{\rm raw}u/a_e,\quad
 b_{\rm CG}=\norm{r_1}^2/\norm u^2,\quad
 \widehat p_1=-r_1-b_{\rm CG}u,
\]
the second exact length is
\begin{equation}\label{eq:alphadyadic}
 \alpha_1(\delta)=\delta z_e(\delta),\quad
 z_e=\frac{a_e\norm{r_1}^2}
              {(n^T\widehat p_1)^2+\delta \widehat p_1^TC\widehat p_1}.
\end{equation}
The limiting cell data in \cref{app:cert} give the interval bounds
\[
 8<a_e(0)<9,\quad 8<z_e(0)<10,\quad
 2<\kappa(0)<12/5.
\]
At the limit, the same check gives linear independence of $u_0$
and $(B_{\rm raw}u)|_{\delta=0}$ and verifies $n^T\widehat p_1\ne0$.
The following form of the second residual extends to $\delta=0$.
\[
 r_2=r_1+\frac{z_e}{a_e}\bigl[n(n^T\widehat p_1)+\delta C\widehat p_1\bigr],
 \qquad \lambda=\frac{g^Tr_2}{\norm g^2},
 \qquad g_0=\frac{u}{c\lambda}.
\]
At the limit, these formulas certify $\lambda\ne0$ and
$1<\norm{g_0}<100$ by interval evaluation.

The second step length can be chosen dyadic. The nonzero
limiting denominator in \eqref{eq:alphadyadic} gives a smooth
extension of $z_e$, and $z_e(0)>8$ gives
$\alpha_1'(\delta)=z_e(\delta)+\delta z_e'(\delta)>0$ near
$\delta_*$ for small $\eps$. Choose an open interval about $\delta_*$
inside $|\delta-\delta_*|<\eps^2$ that keeps the target in the basin.
Its image under $\alpha_1$ contains a dyadic $q=O(\eps)$ with $0<q<1$
for small $\eps$. Set $c=1-\kappa/4$ to make the third step length
$1/4$. The bounds on $\kappa$ give $2/5<c<1/2$.

For the position data, let $p_1=\widehat p_1/(c\lambda)$ be the scaled
second direction and write $s_0=-g_0$, $s_1=q p_1$, and $s_2=-(1-c)B^{-1}g/c$. Set
$x_3=x_*$ and $x_j=x_{j+1}-s_j$ for $j=2,1,0$. In the limit
$s_1\to0$, while $p_1$ has a finite limit, so the whole
second-search segment $[x_1,x_1+p_1]$ has a limit after
translation by $-x_*$. The other points needed below are
$x_2+4s_2$ and $x_2+2s_2$, the two rejected third-search trials.
By the limiting interval bounds and continuity, $1<\norm{g_0}$,
and every entrance gradient, direction, and listed offset from
$x_*$ has norm below $100$ for small $\eps$.

\subsection{Realizing the entire finite bisection word}
Let $x_1$ start the second search with direction $p_1$, and set
$D_e=-g_1^Tp_1>0$. Generate the trial list starting
at $1$, bracketing $q$ in $[0,1]$ after that trial, and raising the
lower endpoint for $\alpha<q$ or lowering the upper endpoint for
$\alpha>q$. Because $q$ is dyadic and strictly between zero and one,
this list reaches $q$ exactly in finitely many bisections. Include zero as a knot
and let $\Delta>0$ be the smallest spacing between these finitely
many knots. Put $\tau=c_1/4$, choose an endpoint value $F_2$, and set
$F_1=F_2+c_1qD_e+\tau\Delta D_e/4$.
At rejected trials assign gradient $g_1$ and value
\begin{equation}\label{eq:rejectedvalues}
 \phi(\alpha)=F_1-c_1\alpha D_e+
 \tau D_e\operatorname{sign}(\alpha-q)
                    \min\{\alpha,|\alpha-q|\}.
\end{equation}
At $q$ assign value $F_2$ and gradient $g_2$. Above $q$, the
Armijo residual is strictly positive, so the first trial at $1$
sets the upper bracket to $1$ in \eqref{eq:searchbracket}.
Below $q$, that residual is strictly negative but the derivative
equals $-D_e<c_2(-D_e)$, so the trial sets the lower bracket.
At $q$, the Armijo slack is $\tau\Delta D_e/4>0$ and
$g_2^Tp_1=0$ by the second exact quadratic line search. The
specified trial list is therefore the actual list.

We bound the interpolation slopes uniformly in the bisection depth. The
signed minimum in \eqref{eq:rejectedvalues} is $1$-Lipschitz, and the
special endpoint slack is at most $\tau\Delta D_e/4$. Consecutive
divided differences are therefore bounded by
$(c_1+5\tau/4)D_e$. Parametrize the line by arclength
$t=\alpha\norm{p_1}$, and join consecutive values by quintic Hermite
polynomials matching the prescribed longitudinal derivatives and zero
second derivatives at each knot. On a normalized interval $s\in[0,1]$,
the basis functions are
\[
 S(s)=10s^3-15s^4+6s^5,\quad
 A(s)=s-6s^3+8s^4-3s^5,\quad
 B(s)=-4s^3+7s^4-3s^5.
\]
For interval length $L_j$, the interpolant is
\[
 h(t)=F_j+(F_{j+1}-F_j)S(s)
          +L_ja_jA(s)+L_ja_{j+1}B(s).
\]
Since $\norm{S'}_\infty=15/8$,
$\norm{A'}_\infty,\norm{B'}_\infty\le1$, and the endpoint
gradients have norm below $100$, the interpolant satisfies
$|h'|<202$ independently of the knot spacing or number of trials.
Put $T=\norm{p_1}$ and $\ell=1/20$. Extend $S$ by zero to the left
of $0$ and by one to the right of $1$. On $[-\ell,0]$ prescribe
$h'(t)=h'(0)S((t+\ell)/\ell)$, and on $[T,T+\ell]$ prescribe
$h'(t)=h'(T)S((T+\ell-t)/\ell)$. Integrate from the respective
endpoint and continue constantly beyond the two buffers.
These extensions match both derivatives through order two at the
joins and retain $|h'|<202$.

Let $v_1=p_1/\norm{p_1}$ and use the base extension
$h(t)+b_1^Tw$, where $w$ is the coordinate perpendicular to the line
and $b_1=g_1-(g_1^Tv_1)v_1$. Only the accepted knot needs a different
transverse gradient $b_2$. Add
\[
 \chi(\norm{X-x_2}^2/r_q^2)(b_2-b_1)^T(X-x_2),
 \qquad r_q\le\min\{\Delta\norm{p_1}/4,1/40\}.
\]
It misses every other query, and its gradient is bounded by
$6\norm{b_2-b_1}$ independently of $r_q$. The resulting tube
interpolant $P$ satisfies $\norm{\nabla P}<2000$. To localize it,
use the cutoff
\[
 \chi_T(X)=
 \chi(100\norm w^2)
 S((t+\ell)/\ell)S((T+\ell-t)/\ell).
\]
It equals one and has zero gradient at every query knot. The two
longitudinal transitions are disjoint, so
$\norm{\nabla\chi_T}\le 50+(15/8)/\ell<100$.

\subsection{Separation, positivity, and the global formula}
The entrance supports are disjoint for small $\eps$. At the limit,
the interval check gives pairwise distances greater than one among
$x_*$ and the three isolated centers, and distances greater than
one from all four points to the second-search segment. These gaps
exceed the sums of the physical support radii, which are $1/10$ for
an isolated cutoff and $3/20$ for the tube.

In limiting angular coordinates, the distance to each $Z_i+kD$
with $|k|\le30$ exceeds $13/100$ for each isolated center and $4/5$
for the entire second-search segment. For the distance from $a$
to $b+[0,1]d$, evaluate the projection parameter
$\min\{1,\max\{0,(a-b)^Td/\norm d^2\}\}$. When the interval test leaves
the endpoint unresolved, use the supporting-line distance as a lower
bound.

To check separation from the angular patches, write
$\bar x=(1,\eps\bar Z)$ in the phase-zero chart, with $\bar Z\to0$.
For a bounded physical offset $v=(v_0,v_\perp)$, the angular coordinate
of $x_*+v$ in that chart is
\[
 \frac{a_e\bar Z+v_\perp}{a_e+\eps v_0}.
\]
The coordinate converges uniformly on bounded offsets to
$v_\perp/a_e(0)$. Since $a_e(0)>8$, the sum of an entrance support
radius and an angular patch radius in the limiting chart is at most
$3/(20\cdot8)+1/20<13/100$.

A patch that meets an entrance support must have bounded relative
rotation index modulo $m$. Both supports subtend angles $O(\eps)$
about their chart axes, and the rotation spacing is asymptotic to
$\eps\norm D$. For bounded indices the angular centers converge to
$Z_i+kD$. The interval bounds cover $|k|\le30$. For $|k|\ge31$,
$\norm D>1$, $\norm{Z_i}<3.2$, and entrance chart norms below eight
give distances greater than $31-3.2-8$. These gaps exceed the
combined radii, so the entrance supports miss every angular patch
for small $\eps$. They also lie outside $B_1(0)$ because their
offsets from $x_*$ are bounded and $x_*$ has radial coordinate
$a_e/\eps\to\infty$.

Let $F_*=f_m(x_*)$ and $M_e=10^6$. Choose
\[
 F_2=F_*+M_e,\quad F_1=F_2+c_1qD_e+\tau\Delta D_e/4,
 \quad F_0=F_1+M_e.
\]
The initial affine jet has value $F_0$ and gradient $g_0$.
The two rejected third-search points have value $F_2+M_e$ and
can be assigned zero gradients. They fail Armijo strictly, giving
trials $1$, $1/2$, and $1/4$ in that order. The third accepted point
is the original target, with value $F_*$. At the first and third
accepted trials the value decrease is $M_e$, which exceeds the
required Armijo decrease since $\norm{g_j},\norm{p_j}<100$
and the accepted lengths are at most one. The corresponding
derivative ratios are zero and $c<c_2$, so both curvature tests
also pass strictly.

Use $\chi$ to patch the three isolated affine jets $J_j$ and the tube
interpolant $P$ into the original objective:
\[
 \widetilde f_m=f_m+\chi_T(P-f_m)+\sum_{j=1}^3\chi_j(J_j-f_m).
\]
The supports are disjoint. All their points lie within $201$ of
$x_*$, so $|f_m-F_*|<402000$ by \eqref{eq:sharpbounds}. On the
tube, $|P-F_2|<50000$ follows from $|h'|<202$, $T<100$, the
buffers and transverse radius, and $\norm{b_2-b_1}<200$.
Each affine jet has center value at least $F_*+M_e$ and varies
by at most $10$ on its ball. Thus every patch raises the objective.
The cutoff gradients are bounded by $100$ and each active
interpolating function differs from $f_m$ by less than $3M_e$.
Differentiating the patched formula and using disjointness gives
$\norm{\nabla\widetilde f_m}<2000+100(3M_e)<10^9$ off zero.
Continuity at zero yields the same global Lipschitz bound. The function is semialgebraic and
$C^2$ off zero, and it equals $f_m$ on $B_1$ and on all future angular
patches. This proves \cref{lem:baseentry}.

\section*{Acknowledgments}
We constructed the counterexample in this paper with the help of ChatGPT. After using
this tool, the author reviewed and edited the content as needed and take responsibility for the content of the publication. We also sincerely thank Qiyue Tang of Tsinghua University for his helpful suggestions and technical assistance. 

\bibliographystyle{plainnat}
\bibliography{references}
\end{document}